\documentclass[11pt,letterpaper]{article}
\usepackage[margin=1in]{geometry}
\usepackage[T1]{fontenc}
\usepackage{amsmath,amssymb,amsthm}
\usepackage{xcolor}
\usepackage{setspace}
\usepackage{microtype}
\usepackage{fancyhdr}
\usepackage{needspace}
\usepackage{tikz}
\usepackage{float}
\usepackage{algorithm,algpseudocode}
\definecolor{inkpurple}{RGB}{0,0,0}
\definecolor{inkred}{RGB}{232,54,35}
\definecolor{inkblue}{RGB}{0,0,0}
\usepackage[hidelinks]{hyperref}

\theoremstyle{plain}
\newtheorem{theorem}{Theorem}

\newtheoremstyle{purplelemma}{3pt}{3pt}{\itshape}{0pt}{\color{inkpurple}\bfseries}{.}{.5em}{}
\theoremstyle{purplelemma}
\newtheorem{lemma}{Lemma}
\newtheorem{claim}{Claim}
\newtheorem{corollary}[theorem]{Corollary}
\theoremstyle{definition}

\theoremstyle{remark}

\algrenewcommand\algorithmicrequire{\textbf{Input:}}
\algrenewcommand\algorithmicensure{\textbf{Output:}}

\newcommand{\norm}[1]{\lVert #1\rVert}
\newcommand{\arxiv}[1]{\href{https://arxiv.org/abs/#1}{arXiv:#1}}

\hypersetup{pdftitle={An improved bound for Bilu--Linial graph signings in deterministic polynomial time},
  pdfauthor={Jonatan Beiruty},pdfsubject={Spectral graph theory and deterministic algorithms}}
\title{An improved bound for Bilu--Linial graph signings in deterministic polynomial time}
\author{Jonatan Beiruty}
\date{}

\begin{document}
\normalsize
\maketitle

\begin{abstract}
We give a deterministic polynomial-time algorithm that finds an edge signing of any finite simple \(n\)-vertex graph of maximum degree at most \(d\ge 3\) whose signed adjacency matrix has operator norm strictly less than \(\sqrt{5(d-1)}\approx 2.23607\,\sqrt{d-1}\). This improves the best known universal upper bound for two-sided graph signing. The algorithm chooses each sign from a weighted sum of earlier signs and makes \(O(n)\) vertex updates. It uses \(O(n^4)\) arithmetic operations on rational numbers of polynomial bit length.
\end{abstract}

\setcounter{section}{-1}
\section{Introduction}
Let \(G=(V,E)\) be a finite simple undirected graph. For a signing \(s:E\to\{-1,+1\}\), the signed adjacency matrix \(A_s\) has entry \(s(uv)\) on each edge \(uv\) and zero elsewhere. Since \(A_s\) is real symmetric, its operator norm is the largest absolute value of its eigenvalues.

Bilu and Linial~\cite{BL} asked whether every finite simple \(d\)-regular graph has a signing with \(\norm{A_s}\le2\sqrt{d-1}\). \textcolor{inkblue}{Xu disproved the conjecture for cubic graphs~\cite{XuCounterexample}, and our earlier paper~\cite{JB} extended the counterexamples to every degree \(d\ge3\).}

In the same paper~\cite{JB}, we proved that every finite simple graph of maximum degree at most \(d\ge3\) admits a signing with \(\norm{A_s}<(1+\sqrt2)\sqrt{d-1}\). Here we improve this bound to \(\sqrt{5(d-1)}\) and give a deterministic polynomial-time algorithm that finds such a signing.

Jadbabaie, Saberi, and Sra~\cite[Corollary~5.1(ii)]{JSS} gave a deterministic polynomial-time algorithm that simultaneously bounds the signed adjacency norm and the maximum absolute signed degree by \(9.53\sqrt d\). They also gave a randomized algorithm that achieves the sharper adjacency bound \(2\sqrt{2(d-1)}\) in expected polynomial time~\cite[Theorem~6.1]{JSS}. For bipartite graphs, Xu~\cite{XuAlg} gave a deterministic polynomial-time algorithm attaining the conjectured bound \(2\sqrt{d-1}\).

Our algorithm follows the vertex insertion and deletion framework of the randomized algorithm of Jadbabaie, Saberi, and Sra. Before inserting a vertex, we test whether to delete an active neighbor. If the insertion goes ahead, we choose the new edge signs one at a time, as in Xu's algorithm~\cite{XuAlg}, with weights chosen to control both ends of the spectrum. To bound the number of updates, we modify the determinant score from~\cite{JB} by a factor that depends on the number of active edges.

\newpage
{\color{black}
\begin{theorem}\label{thm:main}
Let \(d\ge3\) be an integer. Given a finite simple \(n\)-vertex graph \(G\) of maximum degree at most \(d\), a deterministic algorithm finds an edge signing \(s\) such that
\[
                     \norm{A_s}<\sqrt{5(d-1)}.
\]
The algorithm uses \(O(n)\) vertex insertions and deletions and \(O(n^4)\) rational arithmetic operations, with polynomial bit complexity.
\end{theorem}
}

\begin{corollary}[Existence of a good signing]\label{cor:good-signing}
Every finite simple graph \(G\) of maximum degree at most \(d\ge3\) admits an edge signing \(s\) such that \(\norm{A_s}<\sqrt{5(d-1)}\).
\end{corollary}

\section{The algorithm}\label{sec:algorithm}
We sign each connected component separately with the same degree bound $d$, since the norm of the full signing is the largest component norm. For $d=3$, the all-positive signing has norm at most $3<\sqrt{10}$ by the row-sum bound. For the rest of the section, assume $d\ge4$ and set $r^2=5(d-1)$.

\paragraph{Notation.} For \(K\subseteq V\), let \(\Omega_K=\{-1,+1\}^{E(G[K])}\) be the set of all edge signings of \(G[K]\). Write
\[
\mathcal P=\{(K,s):K\subseteq V,\ s\in\Omega_K\}.
\]
This includes the empty set with its empty signing.

For a pair \((K,s)\), let \(A_K=A_K(s)\) be the signed adjacency matrix of \(G[K]\). We call the pair \emph{good} if \(\norm{A_K}<r\). Equivalently, both matrices \(Q_K^\pm=I\pm A_K/r\) are positive definite. The empty pair is good.

In the algorithm, we first order the vertices by a depth-first search postorder and place them in a queue. Starting with the empty pair, we maintain a good pair \((K,s)\) and process the vertex \(v\) at the front of the queue. If \(v\) passes the \emph{insertion test}, we choose signs for its edges to \(K\) and extend \((K,s)\) to a good pair \((K\cup\{v\},s')\). If \(v\) fails the test, we remove a neighbor from \(K\), erase its incident signs, and put it at the front of the queue.

The correctness and running time of the algorithm follow from three lemmas. Lemma~\ref{lem:goodness} shows that the active pair \((K,s)\) stays good throughout the algorithm, so at termination we have a good signing of all of \(G\). Lemma~\ref{lem:updates} shows that the algorithm terminates after \(O(n)\) vertex updates. Lemma~\ref{lem:cost} shows that each update uses \(O(n^3)\) rational arithmetic operations on numbers of polynomial bit length. Thus the algorithm uses \(O(n^4)\) arithmetic operations and runs in polynomial time.

\paragraph{Insertion test and the new signs.} Suppose we want to add \(v\notin K\). Let \(U=N_G(v)\cap K\) be its neighbors already in \(K\), let \(k=|U|\). Set \(p=k/r^2\).

The insertion test is whether
\[
\sum_{i\in U}\bigl((Q_K^+)^{-1}+(Q_K^-)^{-1}\bigr)_{ii}\le\frac{10}{3}k.
\]
When \(k>0\), the average of these diagonal entries must be at most \(10/3\). When \(k=0\), the test passes automatically.

If \(v\) fails the insertion test, we remove the first \(u\in U\) whose diagonal entry in \((Q_K^+)^{-1}+(Q_K^-)^{-1}\) exceeds \(10/3\), erase its incident signs, and put \(u\) at the front of the queue.

If \(v\) passes the insertion test, we sign its edges to \(K\) in vertex order using the symmetric matrix
\begin{equation}\label{eq:quadratic}
       C_U=2\bigl((Q_K^+)^{-1}+(Q_K^-)^{-1}\bigr)_U+\frac{p}{r^2}\,A_U^2 .
\end{equation}
For a matrix \(M\) indexed by \(K\), the subscript \(U\) denotes restriction to the rows and columns indexed by \(U\). In particular, \(A_U\) is the signed adjacency matrix of \(G[U]\).
For each \(i\in U\), let \(\varepsilon_i\) be the sign assigned to \(iv\), given by
\[
\varepsilon_i=
\begin{cases}
+1, & \text{if } \displaystyle\sum_{j\in U,\,j<i}(C_U)_{ij}\varepsilon_j\le0,\\
-1, & \text{otherwise}.
\end{cases}
\]
Here \(\varepsilon_j\) are the signs already assigned to the edges \(jv\).

\begin{algorithm}[H]
\caption{Vertex insertion and deletion}\label{alg}
\small
\begin{algorithmic}[1]
\Require A nonempty connected graph \(G=(V,E)\), a vertex order, and a degree bound \(d\ge4\).
\Ensure A signing \(s\) of \(E\) with \(\norm{A_s}<r\).
\State Build a depth-first tree rooted at \(\min V\), scanning neighbors in vertex order.
\State Fill a queue \(Q\) in tree postorder (children before parents). Set \(K\gets\varnothing,\ s\gets\varnothing\).
\While{\(Q\) is nonempty}
  \State Let \(v\) be the front of \(Q\). Set \(U\gets N_G(v)\cap K\) and \(k\gets |U|\).
  \If{\(\sum_{i\in U}\bigl((Q_K^+)^{-1}+(Q_K^-)^{-1}\bigr)_{ii}>\frac{10}{3}k\)}
    \State Take the first \(u\in U\) with \(\bigl((Q_K^+)^{-1}+(Q_K^-)^{-1}\bigr)_{uu}>\frac{10}{3}\). Remove \(u\) from \(K\) and erase its incident signs.
    \State Push \(u\) onto the front of \(Q\), immediately before \(v\).
  \Else
    \For{\(i\in U\) in vertex order}
      \State Set \(\varepsilon_i\gets+1\) if \(\sum_{j\in U,\,j<i}(C_U)_{ij}\varepsilon_j\le0\), and \(\varepsilon_i\gets-1\) otherwise.
    \EndFor
    \State Pop \(v\) from \(Q\), insert it into \(K\), and set \(s(iv)\gets\varepsilon_i\) for each \(i\in U\).
  \EndIf
\EndWhile
\State \Return \(s\).
\end{algorithmic}
\end{algorithm}

\section{Preservation of goodness}

In this section, we prove that inserting or deleting a vertex preserves the goodness of the active pair \((K,s)\).

\begin{lemma}[Goodness is preserved under updates]\label{lem:goodness}
Suppose $(K,s)$ is a good pair, and let $v\notin K$ be the vertex being processed. If $v$ passes the insertion test and is inserted with the signs chosen by the algorithm, then the resulting pair $(K\cup\{v\},s')$ is good. If the test instead causes the algorithm to delete a selected vertex $u\in K$, then the restricted pair $(K\setminus\{u\},s|_{E(G[K\setminus\{u\}])})$ is good.
\end{lemma}

\hypertarget{insertion-proof-notation}{}To prove Lemma~\ref{lem:goodness}, we first express the condition for a proposed insertion to preserve goodness. Using the edge signs \(\varepsilon_i\) from the insertion rule, define \(c\in\mathbb R^K\) by \(c_i=\varepsilon_i/r\) on \(U\) and \(c_i=0\) elsewhere. Write \(c_U=c|_U\). Then \(\norm{c}^2=p\).

With \(v\) listed last, the two matrices for the extended pair are
\[
Q_{K\cup\{v\}}^\pm(s')
=\begin{pmatrix}Q_K^\pm & \pm c\\ \pm c^{\mathsf T} & 1\end{pmatrix}.
\]
For a block matrix \(B=\begin{pmatrix}A&b\\ b^{\mathsf T}&1\end{pmatrix}\) with \(A\) positive definite, the Schur complement of \(A\) is \(1-b^{\mathsf T}A^{-1}b\). The matrix \(B\) is positive definite exactly when this scalar is positive, and
\[
\det B=\det A\,(1-b^{\mathsf T}A^{-1}b).
\]

Since \(Q_K^\pm\) are positive definite, the costs \(q_\pm=c^{\mathsf T}(Q_K^\pm)^{-1}c\) are nonnegative and are strictly positive when \(c\ne0\). By the scalar Schur complement criterion, the extended pair is good exactly when both \(1-q_+>0\) and \(1-q_->0\), or equivalently when \(q_+<1\) and \(q_-<1\). The determinant formula also gives \(\det Q_{K\cup\{v\}}^\pm(s')=\det Q_K^\pm(1-q_\pm)\), which we use later to compute the score ratio.

In the proof below, we bound the sum \(S=q_++q_-\) and use the quadratic form \(z=c_U^{\mathsf T}(A_U/r)c_U\).

\begin{proof}[Proof of Lemma~\ref{lem:goodness}]
We use the \hyperlink{insertion-proof-notation}{notation for a proposed insertion} introduced above.

For a deletion, the two new matrices \(Q_{K\setminus\{u\}}^\pm\) are principal submatrices of the positive definite matrices \(Q_K^\pm\), so both are positive definite.

For an insertion, recall that \(p=k/r^2\), where \(k=|U|\). The extension criterion reduces the proof to showing \(q_+<1\) and \(q_-<1\). Since \(Q_K^\pm\) are positive definite, \(q_\pm\ge0\), so it suffices to show \(S<1\). Set \(L=c_U^{\mathsf T}C_Uc_U\). We will prove that
\begin{equation}\label{eq:mixed}
2S+z^2\le L\le\frac{20}{3}p+\frac15p^2.
\end{equation}
Since \(k\le d\), \(r^2=5(d-1)\), and \(d\ge4\), we have \(p=k/r^2\le4/15\). It follows from~\eqref{eq:mixed} that
\begin{equation}\label{eq:S-bound}
   S\le\frac{10}{3}p+\frac{p^2}{10}
   \le\frac72p\le\frac{14}{15}<1.
\end{equation}
Thus both Schur complements are positive. It remains to prove the two inequalities in~\eqref{eq:mixed}.

For the upper bound, expanding \(L\) gives
\[
   r^2L=\operatorname{tr}(C_U)
   +2\sum_{i\in U}\varepsilon_i
      \sum_{\substack{j\in U\\j<i}}(C_U)_{ij}\varepsilon_j.
\]
The sign rule chooses each \(\varepsilon_i\) so that its contribution to the outer sum is nonpositive. Hence \(L\le\operatorname{tr}(C_U)/r^2\). By the definition of \(C_U\),
\[
\frac{\operatorname{tr}(C_U)}{r^2}
=\frac{2}{r^2}\sum_{i\in U}
\bigl((Q_K^+)^{-1}+(Q_K^-)^{-1}\bigr)_{ii}
+\frac{p}{r^4}\operatorname{tr}(A_U^2).
\]
The insertion test bounds the diagonal sum \(\sum_{i\in U}\bigl((Q_K^+)^{-1}+(Q_K^-)^{-1}\bigr)_{ii}\) by \(\frac{10}{3}k\). Also, each vertex of \(U\) is adjacent to \(v\notin U\), so it has at most \(d-1\) neighbors in \(U\). Thus \(\operatorname{tr}(A_U^2)=2|E(G[U])|\le k(d-1)\). Substituting \(k=pr^2\) and \(d-1=r^2/5\) gives
\(L\le \frac{\operatorname{tr}(C_U)}{r^2} \le\frac{20}{3}p+\frac15p^2\),
which proves the upper bound in~\eqref{eq:mixed}.

For the lower bound, since \(c\) is supported on \(U\), the definition of \(C_U\) gives \(L-2S=p\left\|(A_U/r)c_U\right\|^2\).
By Cauchy--Schwarz and \(\|c_U\|^2=p\),
\[
z^2=\bigl(c_U^{\mathsf T}(A_U/r)c_U\bigr)^2
\le p\left\|(A_U/r)c_U\right\|^2
=L-2S.
\]
This proves the lower bound in~\eqref{eq:mixed} and completes the proof. This also covers \(U=\varnothing\), for which \(c=0\).
\end{proof}

\section{Counting the updates}

In this section, we bound the total number of vertex insertions and deletions and thereby prove that the algorithm terminates.

\begin{lemma}[The algorithm has \(O(n)\) update events]\label{lem:updates}
On a connected \(n\)-vertex graph, Algorithm~\ref{alg} makes \(O(n)\) insertions and deletions in total.
\end{lemma}

\medskip
To prove this lemma, we use a score function inspired by the determinant weights in the algorithm of Jadbabaie, Saberi, and Sra~\cite{JSS}. We used a similar score function in our \textcolor{inkblue}{earlier paper}~\cite{JB}. Here we modify it to account for the number of edges in \(G[K]\), which helps us obtain a smaller upper bound for the norm of the signed adjacency matrix.

For every pair \((K,s)\in\mathcal P\), define its determinant weight by
\[
 w_K(s):=
 \begin{cases}
 \det Q_K^+(s)\det Q_K^-(s)
 =\det\!\left(I-\dfrac{A_K(s)^2}{r^2}\right),&\text{if }(K,s)\text{ is good},\\[3pt]
 0,&\text{otherwise}.
 \end{cases}
\]
Write \(e_K=|E(G[K])|\), and define the score of \((K,s)\) by
\[
 \Phi(K,s):=t^{|K|}\exp\!\left(\frac{\beta e_K}{r^2}\right)w_K(s),
 \qquad \beta=2,\quad t=\frac52e^{-2/5}.
\]
In particular, the empty pair has score \(1\). When the signing is understood, we abbreviate \(w_K(s)\) by \(w_K\).

\textbf{Remark.} The score \(t^{|K|}w_K\) from our earlier paper~\cite{JB} already gives \(O(n)\) updates at \(r=(1+\sqrt2)\sqrt{d-1}\). To reach \(r=\sqrt{5(d-1)}\), our proof uses the additional edge factor \(e^{\beta e_K/r^2}\). With \(t=\frac52e^{-\beta/5}\), every \(\beta\in[5/4,10/3]\) gives the same nonfinal insertion factor \(901/900\) and monotone deletions. We choose \(\beta=2\) because the edge terms cancel in the score bound. Choosing \(\beta=3\) improves the bound on nonfinal insertions from \(465n\) to \(405n\).

We prove Lemma~\ref{lem:updates} using two claims, one for insertions and one for deletions.

\begin{claim}[Score growth at an insertion]\label{clm:score-insertion}
Every insertion other than the final insertion multiplies the score by at least \(\gamma=\frac{901}{900}>1\).
\end{claim}

\begin{claim}[Score growth at a deletion]\label{clm:score-deletion}
A deletion strictly increases the score.
\end{claim}

\begin{proof}[Proof of Lemma~\ref{lem:updates}]
We first bound the score from above. If \(\lambda_i\) are the eigenvalues of \(A_K(s)\), then
\[
 w_K(s)=\prod_i\left(1-\frac{\lambda_i^2}{r^2}\right).
\]
Since \((K,s)\) is good, each factor lies in \((0,1]\), so \(w_K(s)\le1\). Also, since the maximum degree is at most \(d\),
\(e_K\le\frac{d|K|}{2}\le(d-1)|K|\).
Using \(r^2=5(d-1)\), we can rewrite the explicit score factor as
\[
 t^{|K|}\exp\!\left(\frac{\beta e_K}{r^2}\right)
 =\left(\frac52\right)^{|K|}
 \exp\!\left[-\frac25\left(|K|-\frac{e_K}{d-1}\right)\right]
 \le\left(\frac52\right)^{|K|},
\]
since \(e_K\le(d-1)|K|\). Thus \(\Phi(K,s)\le(5/2)^n\). Consider any stage before the final insertion, and let \(I\) and \(D\) be the numbers of insertions and deletions so far. The score starts at \(1\). By Claims~\ref{clm:score-insertion} and~\ref{clm:score-deletion},
\[
 \gamma^I\le\Phi(K,s)\le(5/2)^n,
 \qquad I\le\frac{n\log(5/2)}{\log\gamma}.
\]
Since \(|K|=I-D\ge0\), we have \(D\le I\). Thus every such stage has only \(O(n)\) updates, so the algorithm cannot continue indefinitely without reaching its final insertion. That final insertion adds at most one more update. Hence the total number of updates is \(O(n)\).
\end{proof}

We now state inequalities that we will later use.

\subsection*{Score ratios and shared estimates}

\paragraph{Score ratios.} We compare the score after each update with the score before it. For an insertion of a vertex with \(k\) neighbors in \(K\), put \(T(p):=t e^{\beta p}=\frac52 e^{2(p-1/5)}\). The Schur determinant formula gives
\begin{equation}\label{eq:insertion-score-ratio}
 \frac{\Phi(K\cup\{v\},s')}{\Phi(K,s)}
 =T(p)(1-q_+)(1-q_-)
 =T(p)(1-S+q_+q_-).
\end{equation}

\paragraph{Cauchy--Schwarz inequalities.} Let \((K,s)\) be a good pair, and let \(c\) encode any choice of signs on the edges from \(v\notin K\) to \(K\). Recall that \(p=\|c\|^2=k/r^2\) and \(z=c_U^{\mathsf T}(A_U/r)c_U\). Since \(Q_K^\pm=I\pm A_K/r\) and \(c\) is zero outside \(U\),
\[
c^{\mathsf T}Q_K^\pm c
=c^{\mathsf T}c\pm c^{\mathsf T}(A_K/r)c
=p\pm c_U^{\mathsf T}(A_U/r)c_U
=p\pm z.
\]
Cauchy--Schwarz gives
\begin{equation}\label{eq:cs-cost}
 p^2
 =\left\langle (Q_K^\pm)^{-1/2}c,\,(Q_K^\pm)^{1/2}c\right\rangle^2
 \overset{\mathrm{C\!-\!S}}{\le}
 \bigl\|(Q_K^\pm)^{-1/2}c\bigr\|^2
 \bigl\|(Q_K^\pm)^{1/2}c\bigr\|^2
 =q_\pm(p\pm z).
\end{equation}
For \(p>0\), dividing the two inequalities by their respective positive costs \(q_\pm\) and adding gives
\begin{equation}\label{eq:cs-product}
 p(q_++q_-)\le 2q_+q_-.
\end{equation}
Both inequalities also hold for \(p=0\), since \(c=0\).

We now prove Claim~\ref{clm:score-insertion}.

\begin{proof}[Proof of Claim~\ref{clm:score-insertion}]
By~\eqref{eq:insertion-score-ratio}, the score multiplier for an insertion is \(T(p)(1-q_+)(1-q_-)\). We want to show that it is at least \(901/900\) at every nonfinal insertion.

Every vertex except the last has a neighbor later in the queue. Initially this is its tree parent, and for a requeued vertex it is the vertex that triggered its deletion. Removing the front preserves this property, so \(k\le d-1\) and \(p\le1/5\) at every nonfinal insertion.

Our goal is to bound \(D=(1-q_+)(1-q_-)=1-S+q_+q_-\) from below so that \(T(p)D>1\). We can improve the lower bound on \(D\) in two ways. We can sharpen the upper bound on \(S\), or we can sharpen the lower bound on \(q_+q_-\). The size of \(|z|\) tells us which estimate to use.

We will prove that
\begin{equation}\label{eq:insertion-det-bound}
D\ge h(p):=1-\frac{10}{3}p+\frac{151}{90}p^2.
\end{equation}
If we prove this bound, then \(T(p)D\ge T(p)h(p)\). The function \(T(p)h(p)\) is decreasing on \([0,1/5]\), so
\[
T(p)D\ge T(p)h(p)\ge T(1/5)h(1/5)=\frac{901}{900}.
\]

We now prove the lower bound on \(D\) in two cases. Dividing~\eqref{eq:mixed} by two gives \(S+\frac{z^2}{2}\le \frac{10}{3}p+\frac{p^2}{10}\).

\textbf{Case 1. \(\lvert z\rvert\ge p/2\).} Since \(z^2/2\ge p^2/8\), the estimate above gives \(S\le \frac{10}{3}p-\frac{p^2}{40}\). By~\eqref{eq:cs-product}, \(q_+q_-\ge pS/2\), so
\[
D\ge 1-(1-p/2)S
\ge 1-\frac{10}{3}p+
\left(\frac53+\frac{1-p/2}{40}\right)p^2\ge h(p).
\]

\textbf{Case 2. \(\lvert z\rvert<p/2\).} Here \(p>0\), so~\eqref{eq:cs-cost} gives \(q_\pm\ge \frac{p^2}{p+|z|}\ge \frac{2p}{3}\). Expanding \((q_+-2p/3)(q_--2p/3)\ge0\) gives \(q_+q_-\ge \frac{2p}{3}S-\frac49p^2\).
Using \(S\le \frac{10}{3}p+\frac{p^2}{10}\), we obtain
\[
D\ge 1-(1-2p/3)S-\frac49p^2
\ge 1-\frac{10}{3}p+
\left(\frac{16}{9}-\frac1{10}\right)p^2=h(p).
\]

Thus we have proved the inequality for \(D\).
\end{proof}

We now prove Claim~\ref{clm:score-deletion}.

\begin{proof}[Proof of Claim~\ref{clm:score-deletion}]
Suppose the algorithm deletes \(u\in K\), and write \(K'=K\setminus\{u\}\). Since \(K=K'\cup\{u\}\), the deletion score ratio is the reciprocal of the insertion ratio in~\eqref{eq:insertion-score-ratio} for adding \(u\) back with its former signs. We therefore need to prove that \(\frac{1}{T(p)(1-q_+)(1-q_-)}>1\). The vertex that triggered the deletion is a neighbor of \(u\) outside \(K\), so \(u\) has at most \(d-1\) neighbors in \(K'\) and \(p\le1/5\). For brevity, put
\[
a=\frac{1}{1-q_+}=\bigl((Q_K^+)^{-1}\bigr)_{uu},\qquad
b=\frac{1}{1-q_-}=\bigl((Q_K^-)^{-1}\bigr)_{uu},
\]
where the last equality in each case follows from the block inverse formula. We therefore want to prove that \(ab>T(p)\).
By~\eqref{eq:cs-product}, \(p(q_++q_-)\le 2q_+q_-\). Substituting \(q_+=1-1/a\) and \(q_-=1-1/b\) and multiplying by \(ab\) gives
\[
2(1-p)ab\ge (2-p)(a+b)-2.
\]

The algorithm selected \(u\) for deletion because \(a+b>10/3\). Using this bound and \(p\le 1/5\), we obtain
\[
2(1-p)ab>(2-p)\frac{10}{3}-2
=\frac{14-10p}{3}\ge 4.
\]
Therefore, \(ab>2/(1-p)\).

It remains to show that \(T(p)\le 2/(1-p)\). Since \(T'=2T\), the function \((1-p)T(p)\) has derivative \((1-2p)T(p)>0\) on \([0,1/5]\). Hence \((1-p)T(p)\le \frac45 T(1/5)=2\).
This gives \(T(p)\le 2/(1-p)<ab\), so the deletion strictly increases the score.
\end{proof}

\Needspace{9\baselineskip}
\section{Cost of one update}

In this section, we bound the computational cost of each update. Together with the bound on the number of updates in Lemma~\ref{lem:updates}, this shows that the algorithm runs in polynomial time in \(n\), the number of vertices.

\begin{lemma}[Each update has polynomial bit complexity]\label{lem:cost}
One update uses \(O(n^3)\) rational arithmetic operations. All integers occurring in these operations, including the numerators and denominators of rationals, have bit length polynomial in \(n\) and \(\log(d+1)\).
\end{lemma}

\begin{proof}
If \(K=\varnothing\), the algorithm inserts the next vertex without any sign choices. For nonempty \(K\), form \(J=r^2I-A_K^2\) and compute
\[
M=(Q_K^+)^{-1}+(Q_K^-)^{-1}=2r^2J^{-1}.
\]
Goodness makes \(J\) positive definite. Forming \(J\) and computing its inverse by exact Gaussian elimination take \(O(n^3)\) arithmetic operations. The insertion test and the choice of a vertex to delete take \(O(n)\). For an insertion, form \(C_U=2M_U+(p/r^2)A_U^2\) in \(O(k^3)\) operations. Each of the \(k\) sign choices then uses one row sum of at most \(k\) terms, for \(O(k^2)\) operations in total. Since \(k\le n\), one update takes \(O(n^3)\) arithmetic operations.

For the bit bound, \(\lvert J_{ij}\rvert\le r^2+n\), so exact Gaussian elimination on \([J\mid I]\) uses numbers of bit length polynomial in \(n\) and \(\log(d+1)\)~\cite[Theorem~3.3]{Schrijver}. The remaining calculations form entries of \(C_U\) by rational scaling and addition, and each comparison sums at most \(n\) entries. These operations preserve polynomial bit length.
\end{proof}

We now prove the correctness and running time of the algorithm, as well as Corollary~\ref{cor:good-signing}.

\begin{proof}[Proof of Theorem~\ref{thm:main} and Corollary~\ref{cor:good-signing}]
The empty graph is immediate. By the reductions in Section~\ref{sec:algorithm}, it suffices to sign each nonempty connected component for \(d\ge4\). The empty pair is good, so Lemma~\ref{lem:goodness} preserves goodness up to termination. Lemma~\ref{lem:updates} gives termination with \(K=V\) on each component. Hence the full signed adjacency matrix has norm less than \(r=\sqrt{5(d-1)}\).

Summing the update counts over the components gives \(O(n)\) updates. By Lemma~\ref{lem:cost} these cost \(O(n^4)\) rational arithmetic operations in total and polynomial bit time. Building the initial trees and their postorders takes \(O(n+|E|)\) time with adjacency lists in vertex order.
The algorithm produces a good signing for every graph in the theorem, which proves its existence as stated in Corollary~\ref{cor:good-signing}.
\end{proof}

\section{Interpreting the algorithm}

As I see it, this algorithm is a combination of mainly two ideas. It uses the structure of the algorithm by Jadbabaie, Saberi, and Sra~\cite{JSS} and the score function (that is also inspired by that algorithm) in the existence proof of~\cite{JB}, where I proved the upper bound \((1+\sqrt{2})\sqrt{d-1}\).

In this section, we retrace how one might arrive at the algorithm, focusing on two choices that may seem unexpected at first: the matrix \(C_U\) and the insertion test.

{\color{black}
The choice of \(C_U\) reflects the two goals of an insertion. Keeping \(S=q_++q_-\) small preserves goodness, while making \((1-q_+)(1-q_-)\) large helps us prove that the algorithm terminates. Indeed, \(S<1\) ensures that the insertion produces another good pair (see Lemma~\ref{lem:goodness}).

To bound the number of updates, we modify the score function used in our \textcolor{inkblue}{earlier paper}~\cite{JB} to prove the existence of a good signing. We need the score to grow by a fixed factor greater than \(1\) at each nonfinal insertion and to stay at least as large after a deletion (see Lemma~\ref{lem:updates}). For an insertion, this means keeping \((1-q_+)(1-q_-)\) large. For fixed \(S\), this product is largest when \(q_+=q_-\).
}

{\color{black}
\textbf{Rediscovering \(C_U\).} Now that we have decided that we want to make \(S\) small and \((1-q_+)(1-q_-)\) large, we should start with a lower bound on \(q_\pm\). Since we already control their sum, a lower bound on the smaller cost tells us how far apart the two costs can be. What lower bound should we look for? If there are no edges inside \(K\), then \(Q_K^\pm=I\) and both costs are exactly \(\|c\|^2=p\). So it is natural to ask how far either cost can fall below \(p\) when we put the edges inside \(K\) back. For \(p>0\), the Cauchy--Schwarz inequality~\eqref{eq:cs-cost} gives
\[
q_\pm\ge \frac{p^2}{c^{\mathsf T}Q_K^\pm c}
=\frac{p^2}{p\pm z},
\qquad z=c_U^{\mathsf T}(A_U/r)c_U.
\]
This is where \(z\) enters. Both costs are at least \(p^2/(p+|z|)\), so keeping \(|z|\) small compared with \(p\) keeps either cost from falling far below \(p\).

We want to make both \(S\) and \(|z|\) small. But one choice of signs might give us a smaller \(S\) and a larger \(|z|\) than another. How should we weigh the two? Let us give weight \(a>0\) to \(S\) and weight \(b>0\) to \(z^2\). Since dividing by \(b\) does not change which choice of signs we prefer, we may write the quantity we want to control as \(\lambda S+z^2\), where \(\lambda=a/b\). For a given \(\lambda\), how small can we guarantee this quantity to be by choosing the signs one at a time?

Fix \(\lambda>0\) for the moment. We want to choose the signs so that \(\lambda S+z^2\) is small. To do this, we look for a quadratic form in the signs that bounds this quantity from above. The term \(S\) is already quadratic in the signs. Indeed, writing \(M_U=\bigl[(Q_K^+)^{-1}+(Q_K^-)^{-1}\bigr]_U\), we have \(S=c_U^{\mathsf T}M_Uc_U\). So we only need a quadratic upper bound for \(z^2\). Since \(z=\langle c_U,(A_U/r)c_U\rangle\) and \(\|c_U\|^2=p\), Cauchy--Schwarz gives
\[
z^2\le p\|(A_U/r)c_U\|^2
=c_U^{\mathsf T}\left(\frac{p}{r^2}A_U^2\right)c_U.
\]
Adding the two terms, we obtain
\[
\lambda S+z^2
\le c_U^{\mathsf T}
\underbrace{\left(\lambda M_U+\frac{p}{r^2}A_U^2\right)}_{C_U(\lambda)}
c_U.
\]
For a fixed \(\lambda\), we use the quadratic form \(c_U^{\mathsf T}C_U(\lambda)c_U\) to guide the choice of each new edge sign.

As in Xu's algorithm for bipartite graphs~\cite[Lemma~2.3]{XuAlg}, we choose the signs one at a time using a weighted sum of the previously chosen signs. Write \(C=C_U(\lambda)\), and suppose that \(\varepsilon_1,\ldots,\varepsilon_{i-1}\) have already been chosen. The contribution from \(\varepsilon_i\) and the previously chosen signs is
\[
\frac{2}{r^2}\,\varepsilon_i
\underbrace{\sum_{j<i}C_{ij}\varepsilon_j}_{B_i}.
\]
The sum \(B_i\) is already known, so we choose \(\varepsilon_i\) with the opposite sign. If \(B_i=0\), either choice works. In particular, we may choose the first sign arbitrarily. Each off-diagonal term is counted exactly once, when the later of its two signs is chosen. Since \(\varepsilon_i B_i\le 0\) at every step,
\[
c_U^{\mathsf T}C_U(\lambda)c_U
=\frac{1}{r^2}\left(\operatorname{tr}(C_U(\lambda))
+2\sum_{i=1}^k\varepsilon_i B_i\right)
\le \frac{\operatorname{tr}(C_U(\lambda))}{r^2}.
\]
The right-hand side is exactly the average under independent uniform signs, since every off-diagonal term has average zero. Thus the chosen signs satisfy
\[
\lambda S+z^2\le \frac{\operatorname{tr}(C_U(\lambda))}{r^2}.
\]

Several choices of \(\lambda\) suffice. In our first proof we chose \(\lambda=1-p\), which also gives \(O(n)\) updates. We later changed to \(\lambda=2\) because it makes the calculations in Claim~\ref{clm:score-insertion} slightly simpler. With this choice, we only need to consider whether \(|z|\) is smaller or larger than \(p/2\).

\textbf{Insertion test.} It remains to understand the insertion test. We now know how to choose the signs once we decide to insert \(v\). But how do we decide whether to insert \(v\) in the first place?

Let's start with just \textbf{goodness}. Before choosing the signs, how can we tell whether inserting \(v\) will preserve goodness? By Lemma~\ref{lem:goodness}, \(S<1\) is enough. Although \(S\) depends on the signs, our rule with \(\lambda=2\) gives
\[
2S\le 2S+z^2\le \frac{\operatorname{tr}(C_U(2))}{r^2}.
\]
The right-hand side is known before we choose the signs. Thus \(\operatorname{tr}(C_U(2))/(2r^2)<1\) gives a first insertion test that guarantees goodness. What should we test if we also want the insertion to increase the score?

Consider the endpoint \(p=1/5\) (the largest value allowed for a nonfinal insertion, since the queue guarantees \(k\le d-1\) and \(p=k/[5(d-1)]\)). At this endpoint, \eqref{eq:cs-product} gives \(q_+q_-\ge S/10\), so the score multiplier in \eqref{eq:insertion-score-ratio} satisfies
\[
\frac52(1-S+q_+q_-)\ge \frac52\left(1-\frac9{10}S\right).
\]
The lower bound equals \(1\) when \(S=2/3=(10/3)p\). This suggests comparing the average of \(S\) under random signs with \((10/3)p\). Since this average is \(\operatorname{tr}(M_U)/r^2\) and \(p=k/r^2\), we arrive at the insertion test
\[
\operatorname{tr}(M_U)\le \frac{10}{3}k,
\]
which also guarantees goodness by Lemma~\ref{lem:goodness}. If the test fails, some neighbor has a diagonal entry greater than \(10/3\), and we delete such a neighbor. Claims~\ref{clm:score-insertion} and~\ref{clm:score-deletion} show why this threshold works for both moves.
}

\paragraph{Use of AI tools.} This work was developed through extensive
discussions with ChatGPT (GPT-6.2 Astra), which were central to developing the
main proof ideas and assisting with revisions and corrections. I prepared the
final paper and take full responsibility for its mathematical content.

\end{document}